\documentclass[11pt,a4paper]{article}
\usepackage[margin=2.5cm]{geometry}
\usepackage{amsmath,amssymb,amsthm}
\usepackage{graphicx}
\usepackage{booktabs}
\usepackage{xcolor}
\usepackage[colorlinks=true,linkcolor=blue!50!black,urlcolor=blue!50!black,citecolor=blue!50!black]{hyperref}

\newtheorem{theorem}{Theorem}
\newtheorem{proposition}{Proposition}
\newtheorem{lemma}{Lemma}
\theoremstyle{remark}
\newtheorem{remark}{Remark}

\newcommand{\pb}{\bar p}
\newcommand{\qb}{\bar q}

\title{Regression-based parameter identification for a reduced-order discrete model of rotary regenerative air preheaters}
\author{%
	Lazizbek Sadullaev\thanks{Department of Mathematics and Statistics, Washington State University, Pullman, WA, USA. Email: \texttt{lazizbek.sadullaev@wsu.edu}. ORCID: \href{https://orcid.org/0009-0003-3746-0502}{0009-0003-3746-0502}}
	\and
	Mansur Bekimov\thanks{V.\,I.~Romanovskiy Institute of Mathematics, Uzbekistan Academy of Sciences, Tashkent, Uzbekistan. Email: \texttt{twms2020@gmail.com}. ORCID: \href{https://orcid.org/0009-0002-0474-2303}{0009-0002-0474-2303}}
}

\date{December 2026}

\begin{document}
	\maketitle
	
	\begin{abstract}
		Rotary regenerative air preheaters transfer heat from flue gas to combustion air through a slowly rotating heat-storing packing. A reduced model of this heat-transfer process, proposed by Azamov and Bekimov, is a two-dimensional linear difference equation with a monomial (anti-diagonal) matrix. This note revisits that model. In particular we obtain closed-form expressions for the transient and steady-state packing temperatures. Further, we prove the asymptotic results for periodic, bounded, convergent and Ces\`aro-summable inflow. Surprisingly, the two-measurement procedure proposed for identifying the heat-transfer coefficients is degenerate, since it returns $\alpha=\beta=0$ for any data; we therefore propose an alternative: the outlet temperatures satisfy a pair of affine recursions whose least-squares fit recovers all four coefficients. Numerical experiments quantify the noise sensitivity and show that the gas- and air-side packing coefficients are intrinsically harder to estimate than the outlet coefficients.
	\end{abstract}
	
	\section{Introduction}
	
	In a rotary regenerative air preheater (RAH) a cylindrical rotor filled with metal packing turns slowly between a hot flue-gas duct and a cold air duct. The packing stores heat on the gas side and releases it on the air side. Accurate knowledge of the packing temperature matters in practice, because packing that is cooled below the acid dew point corrodes, yet this temperature is hard to measure directly.
	
	Classical models describe the process by coupled partial differential equations for the gas, air and packing temperatures \cite{Hausen1983,Kirsanov2007}. Numerical treatments of such models range from one-dimensional schemes to full three-dimensional simulations \cite{Drobnic2006,Heidari2014}. To obtain a simpler but reliable model, Azamov and Bekimov~\cite{AB2016} proposed a different route. Averaging over the gas and air halves of the rotor and over each half-turn of duration $h$ gives a closed linear discrete system in only two state variables, which can be analysed completely. Later, this model was extended to two layers in \cite{BR2018}. 
	
	This note has three purposes. First, several explicit formulas in the original work contain algebraic errors, which propagated into later work \cite{thesis}. We state corrected versions and verify them numerically (Section~\ref{sec:solution}). Second, we give self-contained proofs of the asymptotic results (Section~\ref{sec:asym}). Third, and most importantly for applications, we show that the proposed procedure for identifying the model coefficients from outlet temperatures cannot determine two of the four coefficients, and we replace it with an exact linear-regression formulation, which also provides a consistency test for measured data (Section~\ref{sec:ident}). This last point links the model to the broader programme of learning dynamical models from data \cite{Ljung1999,SINDy2016}, discussed in Section~\ref{sec:disc}. We have aimed to keep the note self-contained, so that every step can be followed.
	
	\section{The model}\label{sec:model}
	
	Let the rotor be split by a fixed plane into an air part $B_A$ and a gas part $B_G$. For $n=0,1,2,\dots$ let $x(n)$ and $y(n)$ be the packing temperatures in $B_A$ and $B_G$, averaged over space and over the time interval $[nh,(n+1)h)$. Let $u(n)$ and $v(n)$ be the corresponding averaged temperatures of the air and the gas leaving the rotor. Let $p(n)$ and $q(n)$ be the inlet temperatures of air and gas. The rotor is assumed to stay still during each half-turn and to turn by $180^\circ$ at its end, and heat exchange obeys Newton's law. Under these assumptions one obtains \cite{AB2016}
	\begin{align}
		x(n+1)&=(1-\beta h)\,y(n)+\beta h\,q(n), & y(n+1)&=(1-\alpha h)\,x(n)+\alpha h\,p(n),\label{eq:model}\\
		u(n)&=p(n)+\gamma h\,\bigl(x(n)-p(n)\bigr), & v(n)&=q(n)+\delta h\,\bigl(y(n)-q(n)\bigr),\label{eq:outlet}
	\end{align}
	with positive coefficients $\alpha,\beta,\gamma,\delta$ that lump the thermophysical properties of the packing and of the two heat carriers. The packing that has just left the gas side, $x(n+1)$, is the packing that was in the gas part during the preceding half-turn, which explains the ``crossed'' structure of \eqref{eq:model}. With $z(n)=(x(n),y(n))^T$ and $r(n)=h\,(\beta q(n),\alpha p(n))^T$, \eqref{eq:model} reads
	\begin{equation}\label{eq:matrix}
		z(n+1)=Az(n)+r(n),\qquad A=\begin{pmatrix}0&1-\beta h\\ 1-\alpha h&0\end{pmatrix}.
	\end{equation}
	We assume the \emph{physical feasibility} condition
	\begin{equation}\label{eq:feas}
		0<\alpha h<1,\qquad 0<\beta h<1,
	\end{equation}
	and write
	\[
	\mu=\sqrt{(1-\alpha h)(1-\beta h)}\in(0,1),\qquad \kappa=\max(1-\alpha h,\,1-\beta h)\in(0,1),\qquad D=\alpha+\beta-\alpha\beta h .
	\]
	Note that $D=\alpha(1-\beta h)+\beta>0$.
	
	\paragraph{Powers of $A$.}
	A direct multiplication gives
	\[
	A^2=\begin{pmatrix}(1-\beta h)(1-\alpha h)&0\\0&(1-\alpha h)(1-\beta h)\end{pmatrix}=\mu^2E,
	\]
	where $E$ is the identity matrix. Hence the eigenvalues of $A$ are $\pm\mu$, and
	\begin{equation}\label{eq:powers}
		A^n=\mu^nE\quad\text{for even }n,\qquad A^n=A^{n-1}A=\mu^{n-1}A\quad\text{for odd }n.
	\end{equation}
	
	\paragraph{Norms.}
	We write $|v|$ for the Euclidean norm of a vector $v\in\mathbb{R}^2$ and $\|M\|=\max_{|v|=1}|Mv|$ for the induced (spectral) norm of a $2\times2$ matrix $M$. By definition $|Mv|\le\|M\|\,|v|$ for every $v$; applying this twice gives $|MNv|\le\|M\|\,\|N\|\,|v|$, that is, $\|MN\|\le\|M\|\,\|N\|$. For $v=(x,y)^T$ we have $Av=((1-\beta h)y,(1-\alpha h)x)^T$, so
	\[
	|Av|^2=(1-\beta h)^2y^2+(1-\alpha h)^2x^2\le\kappa^2(x^2+y^2)=\kappa^2|v|^2,
	\]
	with equality for a suitable unit vector. Thus $\|A\|=\kappa$, and by the product inequality
	\begin{equation}\label{eq:normpow}
		\|A^m\|\le\|A\|^m=\kappa^m\qquad(m=0,1,2,\dots).
	\end{equation}
	Note that $\kappa\ge\mu$, with equality only when $\alpha=\beta$, so in general $\|A\|\neq\mu$.
	
	\paragraph{The solution formula.}
	All results below rest on the following standard representation of the solutions of \eqref{eq:matrix} (the discrete analogue of the well known variation-of-constants formula, sometimes called the Cauchy formula in the literature; see, e.g., \cite{Elaydi2005}).
	
	\begin{lemma}\label{lem:cauchy}
		Let the initial condition $z(0)$ be fixed. Every solution of \eqref{eq:matrix} satisfies
		\begin{equation}\label{eq:cauchy}
			z(n)=A^nz(0)+\sum_{k=0}^{n-1}A^{\,n-1-k}\,r(k), \text{ for } n\ge1.
		\end{equation}
		Hence, 
			\begin{equation}\label{eq:cauchybound}
		|z(n)|\le\kappa^n|z(0)|+\sum_{k=0}^{n-1}\kappa^{\,n-1-k}\,|r(k)|, \text{ for } n\ge1.
	\end{equation}
	\end{lemma}
	The proof of \eqref{eq:cauchy} is a standard induction on $n$. The inequality then follows easily by combining \eqref{eq:cauchy} with  \eqref{eq:normpow}.

	\section{Explicit solution and steady state}\label{sec:solution}
	In this section we study steady states and their behavior. 
	For constant inflow $p(n)\equiv\pb$, $q(n)\equiv\qb$ we write $\bar r=h(\beta\qb,\alpha\pb)^T$.
	
	\begin{proposition}\label{prop:steady}
		Under \eqref{eq:feas}, system \eqref{eq:matrix} with constant inflow has the unique equilibrium $\bar z=(E-A)^{-1}\bar r=(\bar x,\bar y)^T$, where
		\begin{equation}\label{eq:steady}
			\bar x=\frac{\alpha\pb\,(1-\beta h)+\beta\qb}{D},\qquad
			\bar y=\frac{\alpha\pb+\beta\qb\,(1-\alpha h)}{D}.
		\end{equation}
	\end{proposition}
	
	\begin{proof}
		An equilibrium satisfies $\bar z=A\bar z+\bar r$, that is, $(E-A)\bar z=\bar r$. Here
		\[
		E-A=\begin{pmatrix}1&-(1-\beta h)\\-(1-\alpha h)&1\end{pmatrix},
		\]
		and
		\[
		\det(E-A)=1-(1-\alpha h)(1-\beta h)=h(\alpha+\beta-\alpha\beta h)=hD>0,
		\]
		so the equilibrium exists and is unique. Further,
		\[
		(E-A)^{-1}=\frac{1}{hD}\begin{pmatrix}1&1-\beta h\\1-\alpha h&1\end{pmatrix}.
		\]
		Multiplying by $\bar r=h(\beta\qb,\alpha\pb)^T$, the factor $h$ cancels and we obtain
		$\bar x=\bigl(\beta\qb+(1-\beta h)\alpha\pb\bigr)/D$ and $\bar y=\bigl((1-\alpha h)\beta\qb+\alpha\pb\bigr)/D$, which is \eqref{eq:steady}.
	\end{proof}
	
	\begin{remark}
		In the formula for the equilibrium printed in \cite{AB2016}, and reproduced in \cite{thesis}, the factors $(1-\beta h)$ and $(1-\alpha h)$ appear attached to the other terms of the numerators; this is a slip that is easy to make and does not affect the structure of the model. A quick check distinguishes the two versions. If $\alpha=0$, there is no heat exchange on the air side, so at equilibrium both packing temperatures must equal the gas temperature $\qb$. Formula \eqref{eq:steady} gives exactly this, whereas the previously printed formula gives $\bar x=\qb(1-\beta h)$.
	\end{remark}
	
	\begin{proposition}\label{prop:transient}
		Under \eqref{eq:feas}, with constant inflow and $z(0)=(x_0,y_0)^T$, for even $n\ge 0$
		\begin{equation}\label{eq:even}
			z(n)=\mu^n z(0)+(1-\mu^n)\,\bar z ,
		\end{equation}
		and for odd $n\ge1$
		\begin{equation}\label{eq:odd}
			z(n)=\mu^{n-1}Az(0)+\bigl(E-\mu^{n-1}A\bigr)\bar z .
		\end{equation}
		In components, for odd $n$,
		\begin{align*}
			x(n)&=\mu^{n-1}(1-\beta h)\,y_0+\frac{\beta\qb\,(1-\mu^{n+1})+\alpha\pb\,(1-\beta h)(1-\mu^{n-1})}{D},\\
			y(n)&=\mu^{n-1}(1-\alpha h)\,x_0+\frac{\alpha\pb\,(1-\mu^{n+1})+\beta\qb\,(1-\alpha h)(1-\mu^{n-1})}{D}.
		\end{align*}
	\end{proposition}
	
	\begin{proof}
		For $r(k)\equiv\bar r$, the substitution $j=n-1-k$ in Lemma~\ref{lem:cauchy} gives
		\[
		z(n)=A^nz(0)+\sum_{j=0}^{n-1}A^{j}\,\bar r .
		\]
		
		The sum telescopes after multiplication by $E-A$:
		\[
		\left(\sum_{j=0}^{n-1}A^j\right)(E-A)=E-A^n .
		\]
		Since $E-A$ is invertible (Proposition~\ref{prop:steady}) and commutes with every power of $A$, it follows that $\sum_{j=0}^{n-1}A^j\bar r=(E-A^n)(E-A)^{-1}\bar r=(E-A^n)\bar z$. Hence, for every $n\ge0$,
		\begin{equation}\label{eq:constsol}
			z(n)=A^nz(0)+(E-A^n)\,\bar z .
		\end{equation}
		Inserting \eqref{eq:powers} into \eqref{eq:constsol} gives \eqref{eq:even} for even $n$ and \eqref{eq:odd} for odd $n$.
		For odd $n$, the first component of \eqref{eq:odd} is $x(n)=\mu^{n-1}(1-\beta h)\,y_0+\bar x-\mu^{n-1}(1-\beta h)\,\bar y$. By \eqref{eq:steady} and $(1-\alpha h)(1-\beta h)=\mu^2$,
		\[
		(1-\beta h)\,\bar y=\frac{\alpha\pb\,(1-\beta h)+\beta\qb\,\mu^2}{D},
		\]
		so that
		\[
		\bar x-\mu^{n-1}(1-\beta h)\,\bar y=\frac{\beta\qb\,(1-\mu^{n+1})+\alpha\pb\,(1-\beta h)(1-\mu^{n-1})}{D}.
		\]
		This is the stated expression for $x(n)$. The expression for $y(n)$ follows in the same way from the second component, using $(1-\alpha h)\,\bar x=\bigl(\alpha\pb\,\mu^2+\beta\qb\,(1-\alpha h)\bigr)/D$.
	\end{proof}
	
\begin{figure}[t]
		\centering
		\includegraphics[width=0.4\textwidth]{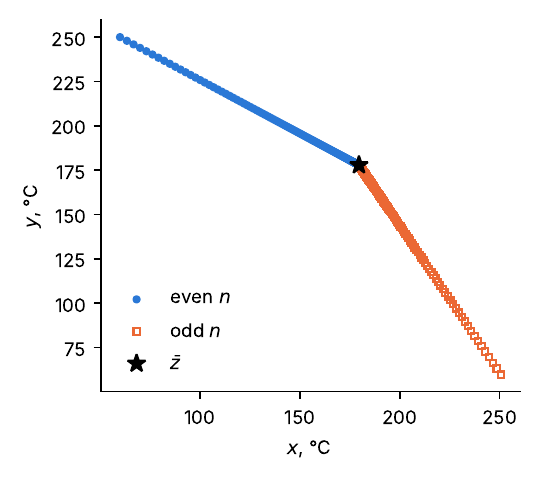}
		\caption{Trajectory in the $(x,y)$ plane from $z(0)=(60,250)$. Even and odd iterates approach $\bar z$ along two different straight lines.}
		\label{fig:phase}
	\end{figure}

	All formulas of Propositions~\ref{prop:steady}--\ref{prop:transient} agree with direct iteration of \eqref{eq:model} to machine precision (maximal deviation $7\cdot10^{-14}$ for $n\le 9$ in the setting of Figure~\ref{fig:phase}).
	
\begin{figure}[t]
		\centering
		\includegraphics[width=0.6\textwidth]{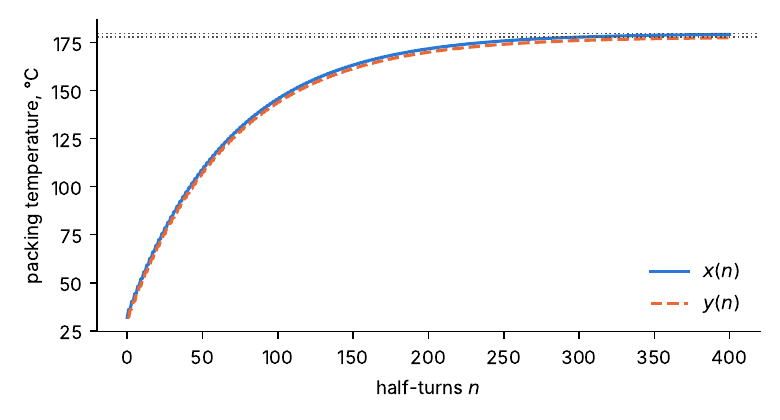}
		\caption{Packing temperatures from a cold start $x(0)=y(0)=\pb$ with $\pb=32\,^\circ$C, $\qb=282\,^\circ$C, $(\alpha,\beta)=(0.048,0.068)$, $h=0.25$. Dotted lines: the equilibrium \eqref{eq:steady}, $\bar z=(179.6,\,177.8)\,^\circ$C. The small saw-tooth comes from the eigenvalue $-\mu$.}
		\label{fig:conv}
	\end{figure}

	\paragraph{Geometry and time scale.}
	By \eqref{eq:even}, the even iterates lie on the segment from $z(0)$ to $\bar z$. By \eqref{eq:odd}, the odd iterates lie on the segment from $z(1)$ to $\bar z$. The trajectory therefore alternates between two straight lines through the equilibrium (Figure~\ref{fig:phase}). This is the signature of the negative eigenvalue $-\mu$. The deviation from equilibrium decays like $\mu^n$, so reaching 1\% of the initial deviation takes $n_{0.01}=\ln(0.01)/\ln\mu$ half-turns. For the illustrative values used below, taken from \cite{AB2016} ($\alpha,\beta=0.048,0.068$, $h=0.25$; following \cite{AB2016} we measure time in minutes, so that $h=0.25$\,min corresponds to 2\,rpm), $\mu=0.9855$ and $n_{0.01}\approx315$ half-turns, about 79 minutes (Figure~\ref{fig:conv}). This agrees with the observation that the air heater operates mostly in steady regimes separated by slower transitions.
	
	\section{Asymptotic behaviour}\label{sec:asym}
	
	The following results are stated in \cite{AB2016}. We give complete proofs of all four parts. The proofs below use only $\|A^m\|\le\kappa^m$.
	
	\begin{theorem}[\cite{AB2016}]\label{thm:asym}
		Assume physical feasibility  conditions \eqref{eq:feas}.
		\begin{itemize}
			\item[(a)] If $r(n)$ is periodic with period $m$, then \eqref{eq:matrix} has a unique $m$-periodic solution, and it is asymptotically stable.
			\item[(b)] If $r(n)$ is bounded, every solution is bounded.
			\item[(c)] If $r(n)\to l$, then $z(n)\to(E-A)^{-1}l$ for every $z(0)$.
			\item[(d)] If $r(n)$ is Ces\`aro summable, $\rho(N):=\frac1N\sum_{k=0}^{N-1}r(k)\to l$, then $\frac1N\sum_{n=1}^{N}z(n)\to(E-A)^{-1}l$.
		\end{itemize}
	\end{theorem}
	
	The proofs of (c) and (d) use the following elementary fact about sums of the form appearing in \eqref{eq:cauchybound}.
	
	\begin{lemma}\label{lem:conv}
		If $a_j\ge0$, $\sum_{j\ge0}a_j<\infty$ and $b_k\to0$, then
		$\sum_{k=0}^{N-1}a_{N-1-k}\,b_k\to0$ as $N\to\infty$.
	\end{lemma}
	
	\begin{proof}
		Let $S=\sum_j a_j$ and $M=\sup_k|b_k|$. Given $\varepsilon>0$, choose $K$ with $|b_k|<\varepsilon$ for $k\ge K$. For $N>K$ we split the sum at $k=K$:
		\[
		\Bigl|\sum_{k=0}^{N-1}a_{N-1-k}b_k\Bigr|
		\le \varepsilon\sum_{k=K}^{N-1}a_{N-1-k}+M\sum_{k=0}^{K-1}a_{N-1-k}
		\le \varepsilon S+M\sum_{j\ge N-K}a_j .
		\]
		Since $K$ is fixed, the last sum is a tail of a convergent series and tends to $0$ as $N\to\infty$. Hence the $\limsup$ of the left-hand side is at most $\varepsilon S$, and since $\varepsilon>0$ is arbitrary, the claim follows.
	\end{proof}
	We now prove Theorem~\ref{thm:asym}. 
	\begin{proof} \emph{Proof of (a).} let $c=\sum_{k=0}^{m-1}A^{\,m-1-k}r(k)$, so that $z(m)=A^mz(0)+c$ by Lemma~\ref{lem:cauchy}. A solution is $m$-periodic if and only if $z(m)=z(0)$: indeed, if $z(m)=z(0)$, then $w(n)=z(n+m)$ satisfies $w(n+1)=Aw(n)+r(n+m)=Aw(n)+r(n)$ and $w(0)=z(0)$, so $w=z$. The condition $z(m)=z(0)$ reads $(E-A^m)z(0)=c$. The matrix $E-A^m$ is invertible: if $(E-A^m)v=0$, then $|v|=|A^mv|\le\kappa^m|v|$ by \eqref{eq:normpow}, so $v=0$. Hence there is exactly one periodic solution, with $z(0)=(E-A^m)^{-1}c$. If $z$ is any other solution, the difference $e$ of the two satisfies $e(n+1)=Ae(n)$, so $|e(n)|\le\kappa^n|e(0)|\to0$; the periodic solution is therefore asymptotically stable.

\emph{Proof of (b).}
		If $|r(k)|\le R$ for all $k$, then \eqref{eq:cauchybound} gives
		$|z(n)|\le|z(0)|+R\sum_{j\ge0}\kappa^j=|z(0)|+R/(1-\kappa)$ for all $n$.

\emph{Proof of (c).}
		Let $w=(E-A)^{-1}l$ and let $e(n)=z(n)-w$ be the deviation from the expected limit. Since $(E-A)w=l$, we have $w=Aw+l$. Subtracting this from $z(n+1)=Az(n)+r(n)$ gives
		\[
		e(n+1)=Ae(n)+\bigl(r(n)-l\bigr),
		\]
		so $e$ solves a system of the form \eqref{eq:matrix} with input $r(n)-l$, which tends to $0$. By the estimate \eqref{eq:cauchybound} applied to this system,
		\[
		|e(n)|\le\kappa^n|e(0)|+\sum_{k=0}^{n-1}\kappa^{\,n-1-k}\,|r(k)-l| .
		\]
		The first term tends to $0$ because $0<\kappa<1$; the system forgets its initial state. The second term tends to $0$ by Lemma~\ref{lem:conv} with $a_j=\kappa^j$, for which $\sum_j a_j=1/(1-\kappa)<\infty$, and $b_k=|r(k)-l|\to0$. Hence $e(n)\to0$, that is, $z(n)\to w$.

\emph{Proof of (d).}
		Let $S_N=\frac1N\sum_{n=1}^{N}z(n)$ and $w=(E-A)^{-1}l$. We show $S_N\to w$.
		
		\emph{Step 1.}
		Adding the equations $z(n+1)=Az(n)+r(n)$ for $n=0,\dots,N-1$ gives
		\[
		\sum_{n=1}^{N}z(n)=A\sum_{n=0}^{N-1}z(n)+\sum_{n=0}^{N-1}r(n).
		\]
		The left-hand side equals $NS_N$, and the last sum equals $N\rho(N)$. The sum $\sum_{n=0}^{N-1}z(n)$ differs from $NS_N$ only in its end terms: it equals $NS_N+z(0)-z(N)$. Hence $NS_N=A\bigl(NS_N+z(0)-z(N)\bigr)+N\rho(N)$, that is,
		\begin{equation}\label{eq:SN}
			(E-A)\,S_N=\rho(N)+\frac{A\bigl(z(0)-z(N)\bigr)}{N}.
		\end{equation}
		
		\emph{Step 2.}
		Multiplying \eqref{eq:SN} by $(E-A)^{-1}$,
		\[
		S_N=(E-A)^{-1}\rho(N)+(E-A)^{-1}A\,\frac{z(0)}{N}-(E-A)^{-1}A\,\frac{z(N)}{N}.
		\]
		The first term tends to $w$ because $\rho(N)\to l$, and the second tends to $0$ because $z(0)$ is fixed. It therefore suffices to show that $z(N)/N\to0$. This is not automatic, since a Ces\`aro summable input may be unbounded.
		
		\emph{Step 3.} We now show that Ces\`aro summability implies $r(k)/k\to0$.
		Each term of $r$ is the difference of two consecutive partial sums:
		\[
		r(k)=\sum_{i=0}^{k}r(i)-\sum_{i=0}^{k-1}r(i)=(k+1)\rho(k+1)-k\rho(k).
		\]
		Dividing by $k\ge1$,
		\[
		\frac{r(k)}{k}=\frac{k+1}{k}\,\rho(k+1)-\rho(k)\longrightarrow l-l=0 .
		\]
		Thus a Ces\`aro summable input may be unbounded, but it grows more slowly than $k$; a single term of size comparable to $k$ would shift the average $\rho$ by an amount that does not tend to $0$.
		
		\emph{Step 4.} Finally, we show that $z(N)/N\to0$.
		By \eqref{eq:cauchybound} with $n=N$, after dividing by $N$ and writing $|r(k)|/N=(k/N)\,(|r(k)|/k)$ with $k/N\le1$ for $1\le k\le N-1$,
		\[
		\Bigl|\frac{z(N)}{N}\Bigr|
		\le\frac{\kappa^N|z(0)|+\kappa^{N-1}|r(0)|}{N}
		+\sum_{k=1}^{N-1}\kappa^{\,N-1-k}\,\frac{|r(k)|}{k}.
		\]
		The first term tends to $0$. The second tends to $0$ by Lemma~\ref{lem:conv} with $a_j=\kappa^j$ and $b_k=|r(k)|/k$ for $k\ge1$ (and $b_0=0$), which tends to $0$ by Step~3. Hence $z(N)/N\to0$, and by Step~2, $S_N\to w$.
	\end{proof}
	
	\section{Identifying the coefficients from outlet temperatures}\label{sec:ident}
	
	The coefficients $\alpha,\beta,\gamma,\delta$ are difficult to compute from first principles, so it is natural to estimate them from measured outlet temperatures $u(n),v(n)$ under constant inflow $\pb,\qb$. Throughout this section let
	\[
	U(n)=u(n)-\pb,\qquad V(n)=v(n)-\qb .
	\]
	Subtracting $\pb$ and $\qb$ from the outlet equations \eqref{eq:outlet} gives
	\begin{equation}\label{eq:outletUV}
		U(n)=\gamma h\,\bigl(x(n)-\pb\bigr),\qquad V(n)=\delta h\,\bigl(y(n)-\qb\bigr),
	\end{equation}
	and with constant inflow the packing equations \eqref{eq:model} read
	\begin{equation}\label{eq:modelconst}
		x(n+1)=(1-\beta h)\,y(n)+\beta h\,\qb,\qquad y(n+1)=(1-\alpha h)\,x(n)+\alpha h\,\pb .
	\end{equation}
	Only the outlet temperatures are measured; the packing temperatures $x(n),y(n)$ are not.
	
	\subsection{The two-measurement procedure is degenerate}\label{sec:degenerate}
	
	\paragraph{The procedure of \cite{AB2016}.}
	The outlet deviations $U(1),U(2),V(1),V(2)$ are measured over two half-turns, and the aim is to recover $\alpha,\beta,\gamma,\delta$. The procedure also assumes $u(0)=\pb$, $v(0)=\qb$; we return to this assumption in Remark~\ref{rem:initial}.
	
	\emph{Measurements at $n=1$.} Setting $n=1$ in \eqref{eq:outletUV} gives
	\begin{equation}\label{eq:id1}
		\gamma h\,\bigl(x(1)-\pb\bigr)=U(1),\qquad \delta h\,\bigl(y(1)-\qb\bigr)=V(1).
	\end{equation}
	
	\emph{Measurements at $n=2$.} Setting $n=2$ in \eqref{eq:outletUV} gives $U(2)=\gamma h\,(x(2)-\pb)$, which contains the new unknown $x(2)$. We eliminate it with the first equation of \eqref{eq:modelconst} at $n=1$, $x(2)=(1-\beta h)\,y(1)+\beta h\,\qb$. Subtracting $\pb$ and regrouping,
	\[
	x(2)-\pb=\bigl(y(1)-\pb\bigr)-\beta h\,\bigl(y(1)-\qb\bigr).
	\]
	The first term is the value $x(2)-\pb$ would have without heat exchange on the gas side, since the packing simply carries its temperature $y(1)$ across the dividing plane; the second term is the heating towards $\qb$ during the half-turn, and it is the only place where $\beta$ appears. In the same way the second equation of \eqref{eq:modelconst} gives $y(2)-\qb=(x(1)-\qb)-\alpha h\,(x(1)-\pb)$. Multiplying by $\gamma h$ and $\delta h$ respectively,
	\begin{equation}\label{eq:id2}
		\gamma h\,\bigl[(y(1)-\pb)-\beta h\,(y(1)-\qb)\bigr]=U(2),\qquad
		\delta h\,\bigl[(x(1)-\qb)-\alpha h\,(x(1)-\pb)\bigr]=V(2).
	\end{equation}
	Equations \eqref{eq:id1}--\eqref{eq:id2} are four equations in the six unknowns $\alpha,\beta,\gamma,\delta,x(1),y(1)$.
	
	\emph{Closing the system.} Expanding the first equation of \eqref{eq:id2},
	\[
	\gamma h\,\bigl(y(1)-\pb\bigr)-\beta\gamma h^2\,\bigl(y(1)-\qb\bigr)=U(2).
	\]
	In \cite{AB2016} the term containing $\beta\gamma h^2$, a product of two small quantities, is neglected, which leaves $\gamma h\,(y(1)-\pb)\approx U(2)$. Dividing this by the first equation of \eqref{eq:id1} eliminates $\gamma h$: $(y(1)-\pb)/(x(1)-\pb)=U(2)/U(1)$. The same steps applied to the second equations, with the term containing $\alpha\delta h^2$ neglected, give $(x(1)-\qb)/(y(1)-\qb)=V(2)/V(1)$. Cross-multiplying,
	\begin{equation}\label{eq:id3}
		U(2)\,\bigl(x(1)-\pb\bigr)=U(1)\,\bigl(y(1)-\pb\bigr),\qquad
		V(2)\,\bigl(y(1)-\qb\bigr)=V(1)\,\bigl(x(1)-\qb\bigr),
	\end{equation}
	a linear system for $x(1),y(1)$ alone. Once it is solved, $\gamma h$ and $\delta h$ follow from \eqref{eq:id1}, and $\alpha h$ and $\beta h$ are computed from the full equations \eqref{eq:id2}.
	
	\begin{proposition}\label{prop:degenerate}
		Let $U(1),V(1)\neq0$. Suppose that $x(1),y(1)$ solve \eqref{eq:id3}, with $x(1)\neq\pb$ and $y(1)\neq\qb$, and that $\gamma h,\delta h$ are taken from \eqref{eq:id1}. Then the values of $\alpha h$ and $\beta h$ obtained from \eqref{eq:id2} are both zero for arbitrary data.
	\end{proposition}
	
	\begin{proof}
		\emph{The value of $\beta h$.} By the first equation of \eqref{eq:id1}, $\gamma h=U(1)/(x(1)-\pb)$. Substituting this into the first equation of \eqref{eq:id2} and multiplying both sides by $(x(1)-\pb)/U(1)$ gives
		\[
		\bigl(y(1)-\pb\bigr)-\beta h\,\bigl(y(1)-\qb\bigr)=\frac{U(2)}{U(1)}\,\bigl(x(1)-\pb\bigr).
		\]
		Solving for $\beta h$,
		\[
		\beta h=\frac{\bigl(y(1)-\pb\bigr)-\dfrac{U(2)}{U(1)}\bigl(x(1)-\pb\bigr)}{y(1)-\qb}.
		\]
		Dividing the first equation of \eqref{eq:id3} by $U(1)$ shows that $\frac{U(2)}{U(1)}(x(1)-\pb)=y(1)-\pb$. The numerator is therefore zero, and $\beta h=0$.
		
		\emph{The value of $\alpha h$.} In the same way, $\delta h=V(1)/(y(1)-\qb)$ by the second equation of \eqref{eq:id1}, and the second equation of \eqref{eq:id2} becomes $(x(1)-\qb)-\alpha h\,(x(1)-\pb)=\frac{V(2)}{V(1)}(y(1)-\qb)$, so that
		\[
		\alpha h=\frac{\bigl(x(1)-\qb\bigr)-\dfrac{V(2)}{V(1)}\bigl(y(1)-\qb\bigr)}{x(1)-\pb}.
		\]
		By the second equation of \eqref{eq:id3}, $\frac{V(2)}{V(1)}(y(1)-\qb)=x(1)-\qb$, so again the numerator vanishes and $\alpha h=0$.
	\end{proof}
	
	\paragraph{Why the approximation fails.}
	Neglecting terms of order $h^2$ is a natural step, and the neglected terms are not large in absolute value: if the initial packing temperatures lie in $[\pb,\qb]$, then \eqref{eq:modelconst} expresses $x(n+1)$ and $y(n+1)$ as convex combinations of values in $[\pb,\qb]$, so all packing temperatures stay in this interval and $|y(1)-\qb|\le\qb-\pb$. The difficulty lies in what these terms carry. The term $\beta\gamma h^2(y(1)-\qb)$ is the only term in \eqref{eq:id2} that involves $\beta$, and similarly for $\alpha$; in fact \eqref{eq:id3} is exactly what \eqref{eq:id2} becomes when $\alpha=\beta=0$. Its size relative to the retained term is $\beta h\,(\qb-y(1))/(y(1)-\pb)$, which is not small when $y(1)$ is close to $\pb$; and even when it is small, discarding it removes all information about $\beta$. Table~\ref{tab:id} illustrates this on exact model data: $\gamma$ and $\delta$ are recovered to within 1--2\%, while $\alpha$ and $\beta$ come out as zero.
	
	\begin{remark}[The initial condition $u(0)=\pb$, $v(0)=\qb$]\label{rem:initial}
		The procedure above was designed so that the packing temperatures need not be known, and its steps do not use the assumption $u(0)=\pb$, $v(0)=\qb$. If this assumption is used in full, it yields more. Since $\gamma,\delta>0$, the relations $U(0)=V(0)=0$ and \eqref{eq:outletUV} give $x(0)=\pb$ and $y(0)=\qb$, and then \eqref{eq:modelconst} gives $x(1)=\qb$ and $y(1)=\pb$. The packing temperatures at $n=1$ are then known, and \eqref{eq:id1}--\eqref{eq:id2} can be solved exactly, without any approximation:
		\[
		\gamma h=\frac{U(1)}{\qb-\pb},\qquad \delta h=-\frac{V(1)}{\qb-\pb},\qquad
		\beta h=\frac{U(2)}{U(1)},\qquad \alpha h=\frac{V(2)}{V(1)} .
		\]
		Two consequences are worth noting. First, in this case $y(1)=\pb$, so the retained term $\gamma h\,(y(1)-\pb)$ vanishes and the neglected term accounts for all of $U(2)$; the approximation is least accurate precisely under this assumption. Second, the feasibility condition \eqref{eq:feas} requires $0<U(2)/U(1)<1$ and $0<V(2)/V(1)<1$. For the data of \cite[Table~1]{AB2016} both ratios are about $1.87$, in agreement with Remark~\ref{rem:data}: these data should be regarded as illustrative. In Table~\ref{tab:id} the procedure is applied in the general setting it was designed for, with $x(1),y(1)$ unknown, which is why initial states other than $(\pb,\qb)$ are used. These observations refine rather than detract from the approach of \cite{AB2016}: the reduced model and the idea of identifying its coefficients from outlet data are retained, and Section~\ref{sec:regression} shows that a regression-based formulation makes the identification exact for arbitrary initial states.
	\end{remark}
	
	\subsection{An exact affine recursion for the outlet temperatures}\label{sec:regression}
	
	Already \cite{AB2016} points out that the least-squares method and tools of mathematical statistics are natural for this inverse problem, while restricting attention to the simplest, two-measurement case. We now show that the least-squares approach can in fact be made exact. The procedure of Section~\ref{sec:degenerate} fails because the unmeasured packing temperatures $x(1),y(1)$ enter as additional unknowns. The idea of this subsection is to remove them altogether: since the outlet equations \eqref{eq:outletUV} can be solved for the packing temperatures, the state can be expressed through measured quantities, and the dynamics then close on the measurements alone.
	
	\begin{proposition}\label{prop:regression}
		For constant inflow, the solutions of \eqref{eq:model}--\eqref{eq:outlet} satisfy, for all $n\ge0$,
		\begin{equation}\label{eq:reg}
			U(n+1)=a_U+b_U\,V(n),\qquad V(n+1)=a_V+b_V\,U(n),
		\end{equation}
		with
		\[
		a_U=\gamma h\,(\qb-\pb),\quad b_U=\frac{\gamma}{\delta}(1-\beta h),\qquad
		a_V=-\delta h\,(\qb-\pb),\quad b_V=\frac{\delta}{\gamma}(1-\alpha h).
		\]
		Consequently, if $V(0),\dots,V(N-1)$ are not all equal and $U(0),\dots,U(N-1)$ are not all equal, then the four coefficients are uniquely determined by $U(0),\dots,U(N)$ and $V(0),\dots,V(N)$:
		\begin{equation}\label{eq:recover}
			\gamma h=\frac{a_U}{\qb-\pb},\quad \delta h=-\frac{a_V}{\qb-\pb},\quad
			\beta h=1-b_U\frac{\delta h}{\gamma h},\quad \alpha h=1-b_V\frac{\gamma h}{\delta h}.
		\end{equation}
		In addition, $b_Ub_V=\mu^2$.
	\end{proposition}
	
	\begin{proof}
		\emph{Step 1: express the packing temperatures through the outlet data.}
		Since $\gamma h,\delta h\neq0$, the relations \eqref{eq:outletUV} can be solved for the packing temperatures:
		\begin{equation}\label{eq:invert}
			x(n)=\pb+\frac{U(n)}{\gamma h},\qquad y(n)=\qb+\frac{V(n)}{\delta h}.
		\end{equation}
		
		\emph{Step 2: the recursion for $U$.}
		Subtract $\pb$ from the first equation of \eqref{eq:modelconst} and substitute $y(n)$ from \eqref{eq:invert}:
		\[
		x(n+1)-\pb=(1-\beta h)\Bigl(\qb+\frac{V(n)}{\delta h}\Bigr)+\beta h\,\qb-\pb
		=(\qb-\pb)+(1-\beta h)\,\frac{V(n)}{\delta h},
		\]
		where the terms in $\qb$ were combined using $(1-\beta h)\qb+\beta h\,\qb=\qb$. Multiplying by $\gamma h$, the left-hand side becomes $U(n+1)$ by \eqref{eq:outletUV}, and we obtain
		\[
		U(n+1)=\gamma h\,(\qb-\pb)+\frac{\gamma}{\delta}(1-\beta h)\,V(n)=a_U+b_U\,V(n).
		\]
		
		\emph{Step 3: the recursion for $V$.}
		In the same way, subtracting $\qb$ from the second equation of \eqref{eq:modelconst} and substituting $x(n)$ from \eqref{eq:invert},
		\[
		y(n+1)-\qb=(1-\alpha h)\Bigl(\pb+\frac{U(n)}{\gamma h}\Bigr)+\alpha h\,\pb-\qb
		=-(\qb-\pb)+(1-\alpha h)\,\frac{U(n)}{\gamma h}.
		\]
		Multiplying by $\delta h$ gives $V(n+1)=-\delta h\,(\qb-\pb)+\frac{\delta}{\gamma}(1-\alpha h)\,U(n)=a_V+b_V\,U(n)$. This proves \eqref{eq:reg}. No term has been neglected, and no assumption on the initial packing temperatures has been made.
		
		\emph{Step 4: each relation is a straight-line fit.}
		By the first relation in \eqref{eq:reg}, the $N$ points $\bigl(V(n),U(n+1)\bigr)$, $n=0,\dots,N-1$, lie on the straight line with intercept $a_U$ and slope $b_U$. Writing $\bar V=\frac1N\sum_{n=0}^{N-1}V(n)$ and $\bar U_+=\frac1N\sum_{n=0}^{N-1}U(n+1)$, the line through these points is given by
		\[
		b_U=\frac{\sum_{n=0}^{N-1}\bigl(V(n)-\bar V\bigr)\bigl(U(n+1)-\bar U_+\bigr)}{\sum_{n=0}^{N-1}\bigl(V(n)-\bar V\bigr)^2},\qquad a_U=\bar U_+-b_U\,\bar V .
		\]
		These are the least-squares formulas; for exact data they return the line itself. The denominator is nonzero exactly when $V(0),\dots,V(N-1)$ are not all equal, which is therefore the condition for $a_U,b_U$ to be uniquely determined. If all $V(n)$ coincide, all points lie on one vertical line and their slope is undetermined. The same argument applied to the points $\bigl(U(n),V(n+1)\bigr)$ determines $a_V,b_V$ when $U(0),\dots,U(N-1)$ are not all equal.
		
		\emph{Step 5: recovering the coefficients.}
		The intercepts give $\gamma h$ and $\delta h$ directly, by the definitions of $a_U$ and $a_V$. Then $\gamma/\delta=\gamma h/\delta h$ is known, and solving $b_U=\frac{\gamma h}{\delta h}(1-\beta h)$ and $b_V=\frac{\delta h}{\gamma h}(1-\alpha h)$ for $\beta h$ and $\alpha h$ gives the last two formulas in \eqref{eq:recover}.
		
		\emph{Step 6: the product of the slopes.}
		In $b_Ub_V$ the factors $\gamma/\delta$ and $\delta/\gamma$ cancel, so $b_Ub_V=(1-\alpha h)(1-\beta h)=\mu^2$.
	\end{proof}
	
	Thus no approximation is involved, and nothing needs to be assumed about the initial packing temperatures. In exact arithmetic two half-turns of data ($N=2$) suffice, since two distinct points determine a line. With noisy data one fits \eqref{eq:reg} by least squares over a longer record, using the formulas of Step~4. The condition that the regressors are not all equal means that the data must come from a transient: at a steady state the outlet temperatures are constant and carry no information about the slopes. The alternation caused by the eigenvalue $-\mu$ (Figure~\ref{fig:conv}) is helpful here, since it spreads the values of $U(n)$ and $V(n)$ over a wider range.
	
	\begin{remark}\label{rem:data}
		Proposition~\ref{prop:regression} also provides a consistency test for data. Since $\gamma,\delta>0$ and $1-\alpha h,\,1-\beta h>0$ by \eqref{eq:feas}, both slopes $b_U$ and $b_V$ must be positive. Consider the values $U(1)=3.61$, $U(2)=6.75$, $V(1)=-2.58$, $V(2)=-4.82$ listed in \cite[Table~1]{AB2016}, together with the assumption $u(0)=\pb$, $v(0)=\qb$ made there, that is,
		$U(0)=V(0)=0$. (In \cite{AB2016} the inlet temperatures are written $p,q$, with
		$p=32\,^\circ$C, $q=282\,^\circ$C, and the tabulated values are the deviations
		$\bar u_k=u_k-p$, $\bar v_k=v_k-q$, which coincide with our $U(k),V(k)$). The first relation in \eqref{eq:reg} at $n=0$ and $n=1$ gives $U(1)=a_U$ and $U(2)=a_U+b_U\,V(1)$, hence $b_U=\bigl(U(2)-U(1)\bigr)/V(1)=-1.22$. In the same way $b_V=\bigl(V(2)-V(1)\bigr)/U(1)=-0.62$. Both are negative, so these data are not consistent with the model under that assumption, and the parameter values listed with them should be regarded as illustrative.
	\end{remark}
	
	\begin{table}[t]
		\centering
		\caption{Identification from exact (noise-free) model data. Parameters as in Figure~\ref{fig:conv}, with $\gamma=0.041$ and $\delta=0.029$.}
		\label{tab:id}
		\begin{tabular}{lcccc}
			\toprule
			Method & $\alpha$ & $\beta$ & $\gamma$ & $\delta$\\
			\midrule
			True values & 0.048 & 0.068 & 0.041 & 0.029\\
			Two-step \cite{AB2016}, $z(0)=(100,150)$ & 0 & 0 & 0.0405 & 0.0296\\
			Two-step \cite{AB2016}, $z(0)=(60,250)$ & 0 & 0 & 0.0414 & 0.0295\\
			Regression \eqref{eq:reg}, any $z(0)$ & 0.048 & 0.068 & 0.041 & 0.029\\
			\bottomrule
		\end{tabular}
	\end{table}
	
	\subsection{Noise sensitivity}\label{sec:noise}
	
\begin{figure}[t]
		\centering
		\includegraphics[width=0.78\textwidth]{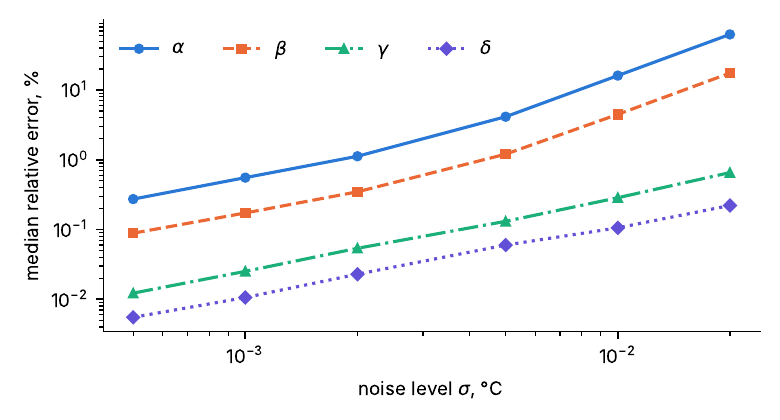}
		\caption{Median relative error of the regression estimates versus measurement noise (500 repetitions, 100 half-turns, cold start).}
		\label{fig:ident}
	\end{figure}

	Real measurements are noisy, and Proposition~\ref{prop:regression} by itself does not say how accurately the coefficients can then be recovered. We therefore carried out a Monte Carlo experiment. We simulated 100 half-turns of \eqref{eq:modelconst} from a cold start $x(0)=y(0)=\pb$, computed $U(n),V(n)$ from \eqref{eq:outletUV}, added independent Gaussian noise with mean $0$ and standard deviation $\sigma$ to every value, fitted \eqref{eq:reg} by least squares and applied \eqref{eq:recover}. This was repeated 500 times for each noise level, and Figure~\ref{fig:ident} shows the median of the relative errors $|\text{estimate}-\text{true value}|/\text{true value}$; the median is used because it is not dominated by a few poor repetitions.
	
	The outlet coefficients $\gamma,\delta$ are recovered accurately: their median errors stay below 1\% up to $\sigma=0.02\,^\circ$C (about $0.7\%$ and $0.2\%$ at this level). The packing coefficients $\alpha,\beta$ are much more sensitive, with median errors of about $63\%$ and $17\%$ at $\sigma=0.02\,^\circ$C. The reason is visible in \eqref{eq:recover}: $\alpha h$ and $\beta h$ are obtained as $1$ minus a quantity close to $1$, so relative errors in $b_U,b_V$ are amplified by roughly $1/(\alpha h)\approx 83$ and $1/(\beta h)\approx 59$. This loss of precision is intrinsic to the problem rather than to the estimator: when $\alpha h,\beta h\ll1$, the packing changes only slightly per half-turn, and the outlet data carry correspondingly little information about $\alpha$ and $\beta$. Longer records, repeated transients, or a direct measurement of the decay rate $\mu$ (note $b_Ub_V=\mu^2$) improve the estimates.
	
	The noise levels in Figure~\ref{fig:ident} should be read relative to the size of the signal. With the illustrative coefficients used here, $U(n)$ varies only between $0$ and about $1.2\,^\circ$C during the simulated transient, and $V(n)$ by less than $1\,^\circ$C, so even $\sigma=0.02\,^\circ$C is a noticeable fraction of the signal. In a real unit the outlet temperature changes are much larger (Section~\ref{sec:disc}), so the relative noise level of a typical thermocouple is correspondingly smaller.
	
	\section{Discussion}\label{sec:disc}
	
	The reduced model \eqref{eq:model}--\eqref{eq:outlet} replaces a conjugate PDE problem by a two-dimensional linear map whose behaviour is completely explicit: a stable equilibrium \eqref{eq:steady}, approached at the rate $\mu$ with alternation between two lines, and robust convergence results for periodic, bounded, convergent and Ces\`aro-summable inflow. Its practical value depends on the coefficients, and Proposition~\ref{prop:regression} shows that they can be identified without approximation by linear regression on outlet temperatures.
	
	Relation \eqref{eq:reg} is the simplest instance of a general idea: if the state can be expressed through the measured quantities, the dynamics become a regression problem over a library of candidate terms. Here the library $\{1,V(n)\}$ (respectively $\{1,U(n)\}$) is dictated by the model. Sparse identification methods such as SINDy \cite{SINDy2016} instead select the active terms from a large library, which would allow one to test whether the outlet data of a real air heater call for nonlinear terms (for example temperature-dependent heat-transfer coefficients) beyond the linear model. The noise sensitivity found above for $\alpha$ and $\beta$ also indicates which quantities such data-driven extensions can and cannot be expected to resolve.
	
	The model is also a convenient test case for the control of cyclic processes. If the air inlet temperature $p(n)$ can be manipulated (for example by a steam air heater upstream of the rotor), system \eqref{eq:matrix} takes the form $z(n+1)=Az(n)+b\,w(n)+c$ with input $w(n)=p(n)$, $b=(0,\alpha h)^T$ and $c=(\beta h\qb,0)^T$. The Kalman matrix
	\[
	[\,b,\;Ab\,]=\begin{pmatrix}0&\alpha h\,(1-\beta h)\\ \alpha h&0\end{pmatrix}
	\]
	has determinant $-(\alpha h)^2(1-\beta h)\neq0$, so the packing temperatures are controllable from the air inlet alone; the same holds for the gas inlet. How the cyclic structure of the process, and random variation of the coefficients, affect the corresponding optimal control problems are natural questions for future work.
	
	Two limitations should be kept in mind. The coefficient values used here are taken from \cite{AB2016} for illustration only. With these values the steady air temperature rise $\gamma h(\bar x-\pb)$ is about $1.5\,^\circ$C, far below that of industrial air heaters, so the values should not be read as representative of a real unit. In addition, the averaging that produces \eqref{eq:model} removes the axial temperature profile of the packing, which matters for cold-end corrosion. Validating the model and the identification procedure on plant data is the natural next step.
	
	\paragraph{Origin of this work.} This note grew out of the first author's M.S.\ thesis \cite{thesis} (Urgench State University, 2022), supervised by the second author.
	
	\paragraph{Code availability.} A Python script that reproduces all figures and numbers in this note is available from the authors on request.
	
	\paragraph{Use of AI tools.} During this work the first author used Claude (Anthropic), an AI assistant.
	Some of the errors corrected here were first noticed by the first author; the observation that the approximation step of the two-measurement procedure discards the information about $\alpha$ and $\beta$ was made with the help of Claude. Claude was also used to help develop the exact regression formulation of Section~\ref{sec:regression} (the use of least squares for this inverse problem is suggested in \cite{AB2016}), to revise and extend the Python code first written for the first author's M.S.\ thesis \cite{thesis} so that it produces the numbers and figures reported here, and to help edit the \LaTeX{} text. All statements, proofs and numerical results were checked by the authors, who take full responsibility for the content.

\end{document}